\documentclass[12pt]{amsart}

\usepackage{amssymb}
\usepackage{microtype}
\usepackage[hidelinks]{hyperref}

\numberwithin{equation}{section}
\newtheorem{theorem}{Theorem}[section]
\newtheorem{proposition}[theorem]{Proposition}
\newtheorem{definition}[theorem]{Definition}
\newtheorem{lemma}[theorem]{Lemma}
\newtheorem{remark}[theorem]{Remark}
\newtheorem{corollary}[theorem]{Corollary}

\newcommand{\osc}{\operatorname{osc}}

\begin{document}
\title[non-parametric mean curvature flow]{Non-parametric mean curvature flow with extra force and contact angle}

\author{Shanze Gao}
\address{School of Mathematics\\
Guangxi University\\
Nanning 530004\\
China}
\address{Guangxi Center for Mathematical Research\\
Guangxi University\\
Nanning 530004\\
China}
\email{gaoshanze@gxu.edu.cn}
\thanks{This research was supported in part by the National Natural Science Foundation of China (Grant No. 12301067), the Guangxi Natural Science Foundation (Grants No. 2025GXNSFAA069291 and No. 2025GXNSFAA069316), and Inclusive Support Policies for the Second Batch of Guangxi Qingmiao Talents.}

\author{Li Ma}
\address{School of Mathematics and Physics\\
University of Science and Technology Beijing\\
Xueyuan Road 30, Haidian\\
Beijing 100083\\
China}
\email{nuslma@126.com}

\begin{abstract}
We study graphic evolutions over bounded smooth domains in $\mathbb{R}^n$ for the mean curvature type flow
\[
u_{t}= \sqrt{1+|Du|^2}\operatorname{div}\left( \frac{Du}{\sqrt{1+|Du|^2}}\right) +f(x)\sqrt{1+|Du|^2}.
\]
Here the surface meets the boundary cylinder at a fixed contact angle and $f$ is a smooth function on $\overline{\Omega}$. We prove global existence of the flow whenever $|\phi|\leq \phi_0<1$ for some $\phi_0\in(0,1)$. We also establish convergence of the global solution to a translating soliton whenever the pair $(f,\phi)$ is admissible, that is, whenever the corresponding translating soliton profile exists. The second part of the paper shows that sufficiently large forcing produces a uniform-in-time gradient estimate. Consequently, in the large forcing regime the translating soliton is constructed directly from the flow, and existence, uniqueness and convergence hold without assuming admissibility. A counterexample shows that such a uniform estimate cannot be expected for arbitrary smooth forcing.
\end{abstract}


\maketitle

\tableofcontents

\section{Introduction}\label{sect1}

In this paper we study a nonparametric mean curvature flow with an extra forcing term for graphs over a bounded smooth domain in $\mathbb{R}^{n}$, under an oblique derivative boundary condition, also called the prescribed contact angle condition. We establish global existence and uniqueness of the flow, study its large-time asymptotic behavior, and prove a uniform-in-time gradient estimate when the forcing is sufficiently large.

Let $\Omega$ be a bounded smooth domain in $\mathbb{R}^{n}$, let $f$ be a smooth function on $\overline{\Omega}$, and let $\gamma$ denote the inward unit normal to $\partial\Omega$. We use the inward normal convention throughout the paper. Assume that $\phi\in C^{\infty}(\partial\Omega)$ satisfies $|\phi|\leq\phi_{0}<1$ for some constant $\phi_{0}\in(0,1)$. The corresponding stationary problem is the prescribed mean curvature equation
\[
\operatorname{div}\left(\frac{Du}{\sqrt{1+|Du|^{2}}}\right)+f(x)=0\qquad\text{in }\Omega,
\]
with the oblique boundary condition
\[
\nu\cdot\gamma=\phi\qquad\text{on }\partial\Omega,
\qquad
\nu=\nu(u)=\frac{(Du,-1)}{\sqrt{1+|Du|^{2}}}.
\]
The existence theory for this elliptic problem remains incomplete in general; we refer to \cite{lieb} for further discussion and references. Classical results on elliptic capillarity and prescribed mean curvature equations can be found in \cite{CF74,Finn86,Ge,Ko,Lieb88,Ser69,SS}.

Given initial data $u_{0}\in C^{\infty}(\overline{\Omega})$ satisfying $\nu(u_{0})\cdot\gamma=\phi$ on $\partial\Omega$, we consider the mean curvature type flow
\begin{align}
&\frac{\partial u}{\partial t}=a^{ij}(Du)D_{i}D_{j}u+f(x)\sqrt{1+|Du|^{2}}
\quad\text{in }\Omega\times[0,\infty),\label{1_1}\\
&D_{\gamma}u=\phi\sqrt{1+|Du|^{2}}
\quad\text{on }\partial\Omega\times[0,\infty),
\qquad
u(\cdot,0)=u_{0}\quad\text{in }\Omega,\label{1_2}
\end{align}
where
\[
a^{ij}(p)=\delta_{ij}-\frac{p_{i}p_{j}}{1+|p|^{2}}
\qquad\text{for }p\in\mathbb{R}^{n}.
\]
Equivalently,
\begin{equation}\label{1_1div}
\frac{u_{t}}{w}=\operatorname{div}\left(\frac{Du}{w}\right)+f(x),
\qquad w=\sqrt{1+|Du|^{2}}.
\end{equation}
Problem \eqref{1_1}--\eqref{1_2} describes the evolution of $\operatorname{graph}(u(\cdot,t))$ under its mean curvature together with the forcing $f(x)$, with a prescribed contact angle on the boundary.

For $f=0$, nonparametric mean curvature flow with boundary conditions has been extensively studied. The case of vertical contact angle, which corresponds to the Neumann boundary condition, was treated by Huisken \cite{Hu}. In the one-dimensional setting, Altschuler and Wu \cite{AW93} studied a class of quasilinear parabolic boundary problems with fixed contact angle and proved convergence to translating solutions. For $n=2$ and strictly convex $\Omega$, they \cite{AW} obtained a uniform gradient estimate and proved convergence to a translating solution under a quantitative curvature-angle condition; the limit is a minimal surface when $\int_{\partial\Omega}\phi\,d\sigma=0$. For general bounded smooth domains $\Omega\subset\mathbb{R}^{n}$ in every dimension, Guan \cite{G} proved global existence for every $\phi\in C^{\infty}(\partial\Omega)$ with $|\phi|\leq\phi_{0}<1$.

Subsequent works have extended these results in several directions. Zhou \cite{Zhou18} investigated nonparametric mean curvature type flows with contact angle conditions in $M\times\mathbb{R}$. Wang, Wei and Xu \cite{WWX19} studied mean curvature flows and prescribed mean curvature type equations with general capillary-type boundary conditions, including translating solutions, the additive eigenvalue problem and large-time asymptotics. Gao, Ma, Wang and Weng \cite{GMWW21} extended \cite{AW} to higher dimensions with nearly vertical contact angle. Casteras, Heinonen, Holopainen and de Lira \cite{CHHL22} proved convergence to a given translating soliton with prescribed contact angle in Riemannian products and generalized the existence results of \cite{GMWW21} to non-Euclidean settings. Ma and Pan \cite{MP24} studied two-dimensional minimal surface flow with the oblique condition on convex planar domains and its translators.

Gradient estimates for related boundary problems have also been extensively investigated. For geometric mean curvature flows with Neumann boundary conditions, regularity and convergence estimates were obtained by Stahl \cite{Sta96a,Sta96b}, while interior estimates for hypersurfaces moving by mean curvature were established by Ecker and Huisken \cite{EH91}. On strictly convex domains, Ma, Wang and Wei \cite{MWW18} studied constant mean curvature surfaces and mean curvature flow with nonzero Neumann boundary data and proved convergence to translating solutions. Further gradient estimates for Neumann and oblique boundary conditions were given by Mizuno and Takasao \cite{MT17}; interior gradient estimates for a mean curvature type flow with nonzero Neumann boundary data were derived by Chen, Gao, Lu and Mao \cite{CGLM22}.

Beyond the unforced case, Gao, Lou and Xu \cite{GLX25} studied constant forcing $f(x)=A$. For general smooth $f$, we show the global existence result below.

\begin{theorem}\label{thm:global}
Let $\Omega\subset\mathbb{R}^n$ be a bounded smooth domain, $f\in C^\infty(\overline{\Omega})$, and $\phi\in C^\infty(\partial\Omega)$ with $|\phi|\leq\phi_0<1$. Let $u_0\in C^\infty(\overline{\Omega})$ satisfy the first-order compatibility condition $D_\gamma u_0=\phi\sqrt{1+|Du_0|^2}$ on $\partial\Omega$. Then Problem \eqref{1_1}--\eqref{1_2} has a unique global classical solution, smooth on $\overline{\Omega}\times(0,\infty)$ and belonging to $C^{2+\alpha,1+\alpha/2}(\overline{\Omega}\times[0,\infty))$ for every $0<\alpha<1$. If all higher-order compatibility conditions hold, then $u\in C^\infty(\overline{\Omega}\times[0,\infty))$. Moreover, for every $T>0$, writing $Q_T:=\overline{\Omega}\times[0,T]$,
\begin{equation}\label{1_3}
\left|\frac{\partial u}{\partial t}\right|\leq C_0:=\|u_t(\cdot,0)\|_{L^\infty(\Omega)}
\qquad\text{in }Q_T,
\end{equation}
and there exist constants $C,K>0$, independent of $T$ and $u$, such that
\begin{equation}\label{1_4}
\sup_{Q_T}w\leq C e^{K\osc_{Q_T}u},
\qquad w=\sqrt{1+|Du|^2}.
\end{equation}
\end{theorem}

If in addition $u$ is bounded uniformly in time, the gradient estimate \eqref{1_4} is also uniform in time, and the flow converges to a prescribed mean curvature graph over $\overline{\Omega}$ satisfying the same contact angle condition. In the stationary case,
\[
-a^{ij}(Du)D_{i}D_{j}u=f(x)\sqrt{1+|Du|^2},
\]
and necessarily $\int_{\partial\Omega}\phi\,d\sigma=\int_\Omega f(x)\,dx$.

To describe the possible translating asymptotic profiles, we introduce the elliptic problem for a pair $(v,\lambda)$:
\begin{equation}\label{eq:bvp}
\left\{
\begin{aligned}
&a^{ij}(Dv)D_{i}D_{j}v+f(x)\sqrt{1+|Dv|^2}=\lambda\quad\text{in }\Omega,\\
&D_{\gamma}v=\phi\sqrt{1+|Dv|^2}\quad\text{on }\partial\Omega,
\end{aligned}
\right.
\end{equation}
where $\lambda$ is a constant satisfying
\begin{equation*}
\lambda=\frac{\int_\Omega f(x)\,dx-\int_{\partial\Omega}\phi\,d\sigma}
{\int_{\Omega}\frac{1}{\sqrt{1+|Dv|^2}}\,dx}.
\end{equation*}
The function $v(x)+\lambda t$ is a translating solution to \eqref{1_1}. We introduce the following terminology.

\begin{definition}\label{BVP4_3}
Let $\Omega$ be a bounded smooth domain in $\mathbb{R}^n$ and let $\phi:\partial\Omega\to(-1,1)$ be smooth. For fixed $f$, we say that the pair $(f,\phi)$ is \emph{admissible} if there exist $v\in C^{2}(\overline{\Omega})$ and $\lambda\in\mathbb{R}$ solving Problem \eqref{eq:bvp}.
\end{definition}

There are many admissible data. For example, given a graph over $\Omega$, let $f$ be its mean curvature function with the appropriate sign and let $\phi$ be the angle function determined by the intersection of that graph with the cylinder $\partial\Omega\times\mathbb{R}$. Then $(f,\phi)$ is admissible with $\lambda=0$.

Our next result shows that, whenever the data are admissible, the global solution of Theorem \ref{thm:global} is asymptotic to the corresponding translating solution. More precisely, after subtracting its linear growth in time, the solution converges to the profile $v$, up to an additive constant.

\begin{theorem}\label{thm:conditional}
Under the assumptions of Theorem \ref{thm:global}, suppose in addition that $(f,\phi)$ is admissible, and let $(v,\lambda)$ solve \eqref{eq:bvp}. Then $\lambda$ is unique, $v$ is unique up to an additive constant, and there exists $c_\infty\in\mathbb{R}$ such that
\[
u(\cdot,t)-\lambda t\longrightarrow v+c_\infty
\qquad\text{in }C^{2,\alpha}(\overline{\Omega})\quad(t\to\infty)
\]
for every $0<\alpha<1$.
\end{theorem}

Theorem \ref{thm:conditional} shows that admissibility guarantees convergence, but it does not by itself provide a criterion for verifying admissibility. Our second main result gives an explicit sufficient condition for a uniform-in-time gradient estimate, from which the existence of a translating soliton and the convergence of the flow follow without assuming admissibility in advance.

\begin{theorem}\label{thm:large-intro}
Let $\Omega\subset\mathbb{R}^n$ be a bounded smooth domain, and let $\phi\in C^\infty(\partial\Omega)$ satisfy $|\phi|\leq\phi_0<1$. There is a constant $C_1>0$, depending only on $n$, $\Omega$, $\phi_0$, and the boundary data $\phi$, such that the following holds. If $f\in C^\infty(\overline{\Omega})$ and $\delta>0$ satisfy
\[
|f(x)|-C_1\sqrt{1+|f(x)|+|Df(x)|}\geq\delta
\qquad\text{for all }x\in\overline{\Omega},
\]
then every smooth initial graph satisfying the prescribed contact angle condition generates a global solution satisfying
\[
\sup_{t\geq0}\|Du(\cdot,t)\|_{L^\infty(\Omega)}<\infty.
\]
Consequently $(f,\phi)$ is admissible, and the flow converges to the unique translating soliton modulo constants. In particular, the result applies to $f_\Lambda(x)=\Lambda b(x)+a(x)$ for all sufficiently large $|\Lambda|$ whenever $a,b\in C^\infty(\overline{\Omega})$ and $\inf_{\overline{\Omega}}|b|>0$.
\end{theorem}

Let us briefly describe the main steps of the proofs. The time-derivative bound \eqref{1_3} first controls the oscillation of $u$ on $Q_T$. To obtain the gradient estimate, we then work with a suitable boundary defining function $d$ and the Harnack-type auxiliary function
\[
\Psi=Ku+Nd+\log\bigl(w-\phi Du\cdot Dd\bigr).
\]
The maximum principle then yields \eqref{1_4} with constants independent of $T$ and the unknown solution. Together with standard parabolic estimates and the continuation theorem, these a priori bounds give the global solution in Theorem \ref{thm:global}. In the large forcing regime analyzed in Section \ref{sect5}, the term $Ku$ is removed and we work with
\[ G=Nd+\log(w-\phi Du\cdot Dd). \]
At an interior maximum of $G$, the estimate gives
\[
|A|^2\leq C\bigl(1+|f|+|Df|\bigr).
\]
Since the mean curvature is $H=u_t/w-f$ and $|H|^2\leq n|A|^2$, this yields
\[
\left|f-\frac{u_t}{w}\right|\leq C_1\sqrt{1+|f|+|Df|}.
\]
Together with the large forcing condition, this gives a bound on $w$ that is uniform in time. A smooth radial counterexample in Section \ref{sect5} shows that the growth condition in Theorem \ref{thm:large-intro} cannot be removed.

Here is the plan of the paper. In Section \ref{sect2}, we derive the basic identities and the time-derivative estimate. In Section \ref{sect3}, we prove the a priori gradient estimate, establish the comparison principles, and then prove Theorem \ref{thm:global}. Section \ref{sect4} is devoted to translating solitons: we prove uniqueness, conditional convergence, and the fact that a uniform-in-time gradient bound implies the existence and uniqueness of a translating soliton. In Section \ref{sect5}, we prove the boundary estimate and the uniform-in-time gradient estimate for large forcing, deduce the large-forcing theorem without assuming admissibility, and give a counterexample showing that no such uniform estimate holds for arbitrary smooth forcing. Section \ref{sect6} contains the energy identity and the convergence to a stationary solution for flows bounded between time-independent barriers.

\section{Notations, formulae, and time derivative estimate}\label{sect2}
First we recall some formulae. Throughout the paper we use the Einstein summation convention. For a smooth function $v$ we set $w_v=\sqrt{1+|Dv|^2}$. Let
\[ a^{i j}=a^{i j}(D u)=\delta_{i j}-\frac{u_{i} u_{j}}{1+|Du|^{2}}, \qquad w:=w_u=\sqrt{1+|Du|^2}. \]
Then we have
\begin{equation}\label{2_1}
\begin{aligned}
a^{i j} u_{i}=\frac{u_{j}}{w^{2}}, \quad a^{i j} u_{i} u_{j}=1-\frac{1}{w^{2}} .
\end{aligned}
\end{equation}

The mean curvature $H$ and the curvature norm $|A|$ of $\operatorname{graph}(u)$ are given by
\begin{equation}\label{2_2}
\begin{aligned}
H=\frac{1}{w} a^{i j} u_{i j}, \quad |A|^{2}=\frac{1}{w^{2}} a^{i j} a^{k l} u_{i l} u_{k j}
\end{aligned}
\end{equation}
respectively. The unit normal to $\operatorname{graph}(u(\cdot, t))$ is
\[ \nu=\left(\frac{D u}{w}, \frac{-1}{w}\right), \quad \text{ i.e., } \quad \nu^{k}=\frac{u_{k}}{w}, \quad 1 \leq k \leq n, \quad \nu^{n+1}=-\frac{1}{w} . \]

A direct calculation gives
\begin{equation}\label{2_3}
\nu_{j}^{k}=\frac{1}{w} a^{k l} u_{l j}, \quad \nu^{j} \nu_{j}^{k}=\frac{1}{w} a^{k l} w_{l} \quad \text{for } k=1, \dots, n
\end{equation}
 and
\begin{equation}\label{2_4}
\begin{aligned}
\nu_{k}^{j} \nu_{j}^{k}=\frac{1}{w^{2}} a^{i j} a^{k l} u_{i l} u_{k j}=|A|^{2}.
\end{aligned}
\end{equation}

Note that
\[
w_t=\frac{1}{w}D_{j}uD_{j}u_t, \ \ \nu^{i}_t=\frac{D_iu_t}{w}-\frac{\nu^i}{w^2}D_{j}uD_{j}u_t.
\]
By \eqref{1_1}, we have
\[
\frac{\partial u_t}{\partial t}=a^{i j} D_{i} D_{j} u_t-(\nu^{i}_t\nu^{j}+\nu^{i}\nu^{j}_t)D_{i} D_{j} u \\
 +\frac{f}{w}D_{j}uD_{j}u_t.
\]
To obtain the gradient estimate, we consider the linearized operator of \eqref{1_1}
\[ L=a^{i j} D_{i} D_{j}+\frac{f}{w}u_{j}D_{j}-\partial_t. \]
Note that, by \eqref{1_1},
\begin{align*}
Lu=a^{i j} D_{i} D_{j}u+\frac{f|Du|^{2}}{w}-\frac{\partial u}{\partial t}=-\frac{f}{w}.
\end{align*}
Using the formula for $\partial_t u_t$ above and
\begin{align*}
\nu^{i}_t\nu^{j}D_{i} D_{j} u=\frac{1}{w} a^{il}D_{l}u_t\nu^{j}D_{i} D_{j} u=\frac{1}{w} a^{lj} w_{j}D_{l}u_t,
\end{align*}
we have
\begin{equation}\label{2_5}
L u_{t}=\frac{2}{w} a^{i j} w_{i} u_{t j}.
\end{equation}

We now give the proof of \eqref{1_3} (see \cite{AW,G}); the constants depend only on the initial and boundary data.
\begin{lemma}\label{lem2_1} Fix any $T>0$ and assume that a smooth solution is defined on $\overline{\Omega}\times[0,T]$.
Then
\[
\sup_{\overline{\Omega}\times[0,T]}u_{t}
\leq \max_{\overline{\Omega}}u_{t}(\cdot,0),
\qquad
\max_{\overline{\Omega}\times[0,T]}|u_{t}|
=\max_{\overline{\Omega}}|u_{t}(\cdot,0)|.
\]
\end{lemma}
\begin{proof}
Set $q=u_t$. By \eqref{2_5}, $q$ satisfies the linear equation
\[
q_t=a^{ij}(Du)q_{ij}+b^i q_i,
\qquad
b^i=f\nu^i-\frac{2}{w}a^{ij}w_j.
\]
Differentiating the boundary condition in \eqref{1_2} with respect to $t$ gives
\[
\beta^i q_i=0\quad\text{on }\partial\Omega\times(0,T],
\qquad
\beta=\gamma-\phi\nu.
\]
Since 
\[\beta\cdot\gamma=1-\phi\nu\cdot\gamma=1-\phi^2\geq1-\phi_0^2>0, \] 
this is a uniformly oblique boundary condition. We test the positive maximum of $q$ on $\overline{\Omega}\times[0,T]$. If a positive maximum were attained at an interior point with $t>0$, the parabolic maximum principle would give a contradiction. If it were attained at a boundary point $(x_0,t_0)$ with $t_0>0$, we choose coordinates so that the positive $x_n$-axis points along the interior normal $\gamma$ at $x_0$. At a boundary maximum, tangential derivatives vanish, so $q_k=u_{kt}=0$ for $k=1,\dots,n-1$. Hence
\[
w_t=\frac{u_nq_n}{w}=\frac{u_nu_{nt}}{w}=\phi(x_0)q_n.
\]
Differentiating \eqref{1_2} in time also gives $q_n=\phi(x_0)w_t$. Therefore
\[
(1-\phi(x_0)^2)q_n=0,
\]
so $q_n=0$. This contradicts the boundary point lemma (Hopf lemma) at a positive boundary maximum. Consequently $q(x,t)\leq\max_{\overline{\Omega}}q(\cdot,0)$. Applying the same argument to $-q$ yields $q(x,t)\geq\min_{\overline{\Omega}}q(\cdot,0)$. Thus $|q(x,t)|\leq\max_{\overline{\Omega}}|q(\cdot,0)|$, and equality follows because the initial slice $t=0$ is included in the maximum.
\end{proof}

From
\begin{align*}
\frac{\partial w}{\partial t}
&=\nu^{k}a^{i j} D_{i} D_{j} u_{k}-\nu^{k}(\nu^{i}_{k}\nu^{j}+\nu^{i}\nu^{j}_{k})D_{i} D_{j} u \\
&\quad +\nu^{k}f_{k}w+\nu^{k}fw_{k},
\end{align*}
\begin{align*}
\nu^{k}a^{i j} D_{i} D_{j} u_{k}=a^{ij}\left(D_{i}(\nu^{k}D_{j} u_{k})-\nu^{k}_{i}u_{kj}\right)=a^{ij}w_{ij}-w|A|^{2}
\end{align*}
and
\begin{align*}
\nu^{k}\nu^{i}_{k}\nu^{j}D_{i} D_{j} u=\frac{1}{w}\nu^{k}a^{lj}w_{j}u_{lk}=\frac{1}{w}a^{lj}w_{j}w_{l},
\end{align*}
we have
\begin{equation}\label{2_6}
Lw =w|A|^2 + \frac{2}{w}a^{ij} w_{i} w_{j} -\nu^{k}f_{k}w .
\end{equation}

From
\begin{align*}
\frac{\partial \nu^{k}}{\partial t}=\frac{1}{w} a^{k l}\left(a^{ij}u_{ijl}-2\nu^{i}_{l}\nu^{j}u_{ij}+f_{l}w+fw_{l}\right),
\end{align*}
\begin{align*}
\frac{1}{w} a^{k l}a^{ij}u_{ijl}&=a^{ij}\left(D_{i}\left(\frac{a^{kl}}{w}u_{jl}\right)-D_{i}\left(\frac{a^{kl}}{w}\right)u_{jl}\right) \\
&=a^{ij}\nu^{k}_{ij}+(\nu^{k}_{i}\nu^{l}+\nu^{k}\nu^{l}_{i})\nu^{i}_{l}+\nu^{m}\nu^{j}_{m}\nu^{k}_{j}
\end{align*}
and
\begin{align*}
\frac{1}{w} a^{k l}\nu^{i}_{l}\nu^{j}u_{ij}=\frac{1}{w^{2}} a^{kl}a^{im}u_{ml}\nu^{j}u_{ij}=\nu^{k}_{m}\nu^{m}_{j}\nu^{j},
\end{align*}
we have
\begin{equation}\label{2_7}
L\nu^k =-|A|^{2}\nu^{k}-a^{kl}f_{l} \quad \text{for } k=1, \ldots, n.
\end{equation}

\section{Gradient estimate, comparison principles, and global existence}\label{sect3}
In this section we prove the a priori gradient estimate, establish the comparison principles, and then deduce global existence. The key ingredient for global existence is the following a priori gradient estimate, which is obtained from a Harnack-type auxiliary function.
 
\subsection{An a priori gradient estimate}

Let $T>0$ and let $u$ be a smooth solution of \eqref{1_1}--\eqref{1_2} on $\overline{\Omega}\times[0,T]$ with initial datum $u_0\in C^\infty(\overline{\Omega})$. For this estimate it suffices to assume that $f\in C^1(\overline{\Omega})$ and $\phi\in C^2(\partial\Omega)$ with $|\phi|\leq\phi_0<1$. We retain the notation introduced in Section \ref{sect2}, in particular $w=\sqrt{1+|Du|^2}$, $a^{ij}=a^{ij}(Du)$, $\nu^k=u_k/w$, and $|A|^2$ as in \eqref{2_2}.

We choose a $C^3$ defining function $d$ on $\overline{\Omega}$ such that $d=0$ on $\partial\Omega$, $d>0$ in $\Omega$, $Dd=\gamma$ on $\partial\Omega$, and $|Dd|\leq1$ on $\overline{\Omega}$; for instance, $d$ may be taken to be the signed distance to $\partial\Omega$ in a boundary layer and extended smoothly into the interior. We extend $\phi$ smoothly to $\overline{\Omega}$, still denoted by $\phi$, such that $|\phi|\leq \phi_0$ and $\phi$ is constant along the inward normal geodesics near the boundary. Then $D_{\gamma}\phi =0$ on $\partial\Omega$. Setting

\[
\rho = 1 - \phi \nu^{k} d_{k},
\]
we have
\[
1 - \phi_{0} \leq \rho \leq 1 + \phi_{0}.
\]

Inspired also by \cite{GMWW21,G,Ko}, for positive constants $N,K$ to be determined below, we introduce the Harnack-type auxiliary function
\begin{equation}\label{eq:3.1}
\Psi = K u + N d + \log \left(w - \phi D u \cdot D d\right).
\end{equation}
Then \eqref{eq:3.1} can be written as
\[
\Psi = K u + N d + \log (w\rho).
\]

\begin{proposition}\label{pro:3.1} 
There are positive constants $N, K, C$, independent of $T$ and $u$, such that
\begin{equation}\label{eq:3.3}
\sup_{\overline{\Omega} \times [0, T]} w \leq C \exp \left(K \osc_{\overline{\Omega} \times [0, T]} u\right).
\end{equation}
Here $N,K$ depend only on $n$, $\phi_0$, $\|f\|_{C^{1}(\overline{\Omega})}$, $\|d\|_{C^{3}(\overline{\Omega})}$ and the extended norm $\|\phi\|_{C^{2}(\overline{\Omega})}$, while $C$ also depends on $\|Du_0\|_{L^{\infty}(\Omega)}$.
\end{proposition}

\begin{proof} Take the maximum point $(x_0, t_0)$ of $\Psi$ on $\overline{\Omega} \times [0, T]$.

\textbf{Case one:} Assume $t_0 > 0$ and the point $x_0$ is on the boundary, i.e., $x_0\in \partial \Omega$. Choose normal coordinates at the point $(x_0,t_0)$ such that $e_n = \gamma$ there. Let Greek indices range from $1$ to $n-1$. We now compute at $(x_0,t_0)$. Note that the extended distance function satisfies $d_{\alpha} = 0$, $d_{n} = 1$, $d_{in} = 0$, and $\phi_n = 0$. The boundary condition gives us

\[
u_{n} = \phi w, \quad \rho = 1 - \phi^{2}, \quad \sum_{\alpha < n} u_{\alpha}^{2} = \left(1 - \phi^{2}\right) w^{2} - 1.
\]

Since tangential derivatives are zero,
\begin{equation}\label{eq:3.4}
\frac{w_{\alpha}}{w} = - K u_{\alpha} + \frac{2 \phi \phi_{\alpha}}{1 - \phi^{2}}.
\end{equation}

Taking the tangential derivative of $d_{i}u_{i} = \phi w$ gives

\[
u_{n \alpha} = - d_{\alpha \beta} u_{\beta} + w \phi_{\alpha} + \phi w_{\alpha}.
\]

Meanwhile,

\[
w_{n} - \phi u_{nn} = \frac{u_{\alpha} u_{\alpha n}}{w}.
\]

Hence the problematic term $u_{nn}$ disappears in the following computation:

\[
\begin{aligned}
& \Psi_{n} = K \phi w + N + \frac{w_{n} - \phi u_{nn}}{w \left(1 - \phi^{2}\right)} \\
& = K \phi w + N - \frac{d_{\alpha \beta} u_{\alpha} u_{\beta}}{w^{2} \left(1 - \phi^{2}\right)} + \frac{u_{\alpha} \phi_{\alpha}}{w \left(1 - \phi^{2}\right)} + \frac{\phi u_{\alpha} w_{\alpha}}{w^{2} \left(1 - \phi^{2}\right)}.
\end{aligned}
\]

Substituting \eqref{eq:3.4} and collecting the terms involving $K$, we obtain

\[
\begin{aligned}
& 0 \geq \Psi_{n} = N - \frac{d_{\alpha \beta} u_{\alpha} u_{\beta}}{w^{2} \left(1 - \phi^{2}\right)} \\
& + \frac{\left(1 + \phi^{2}\right) u_{\alpha} \phi_{\alpha}}{w \left(1 - \phi^{2}\right)^{2}} + \frac{K \phi}{w \left(1 - \phi^{2}\right)}.
\end{aligned}
\]
Here $\Psi_{n}\leq0$ because $e_n$ is the inward normal and $\Psi$ attains its maximum over $Q_T$ at $x_0\in\partial\Omega$. Since $|\phi|\leq\phi_0<1$ and $|Du|/w\leq1$, there exists a constant $C$, depending only on the boundary geometry and boundary data, such that

\[
0 \geq N - C - \frac{CK}{w}.
\]
We fix $N > C + 1$. At a positive-time boundary maximum we then have $w \leq CK$.

\textbf{Case two:}
Assume the maximum point is in the interior of the domain, i.e., $x_{0} \in \Omega$. From now on we fix $N$ as above. The letter $C$ denotes a constant depending only on the known uniform constants and may change from line to line; it does not depend on $K$, $T$, or $u$.

Note that the operator $L$ can be written as
\[
L = a^{ij} D_{i} D_{j} + f \nu^{j} D_{j} - \partial_{t}.
\]

By \eqref{1_1} and \eqref{2_6}-\eqref{2_7} (see also (2.6-7) in \cite{GM25}) we have

\begin{equation}\label{eq:3.5}
\begin{aligned}
& L u = - \frac{f}{w}, \\
& L w = w |A| ^{2} + \frac{2}{w} a^{ij} w_{i} w_{j} - w \nu^{k} f_{k}, \\
& L \nu^{k} = - |A| ^{2} \nu^{k} - a^{k \ell} f_{\ell}.
\end{aligned}
\end{equation}

Applying $L$ to $\rho=1-\phi d_{k}\nu^{k}$ yields

\[
\begin{aligned}
& L \rho = (1 - \rho) |A| ^{2} + \phi d_{k} a^{k \ell} f_{\ell} - a^{ij} \left(\phi d_{k}\right)_{ij} \nu^{k} \\
& - 2 a^{ij} \left(\phi d_{k}\right)_{i} \nu_{j}^{k} - f \nu^{j} \left(\phi d_{k}\right)_{j} \nu^{k}.
\end{aligned}
\]

The eigenvalues of the matrix $(a^{ij})$ are in $(0,1]$. Then $(a^{ij})^2 \leq (a^{ij})$. Combining this with $\nu_{i}^{k} = a^{k\ell}u_{ki} / w$, we obtain

\[
\sum_{k = 1}^{n} a^{ij} \nu_{i}^{k} \nu_{j}^{k} \leq |A| ^{2}.
\]

Then, by the Cauchy--Schwarz inequality,

\begin{equation}\label{eq:3.6}
\begin{aligned}
& L \rho \geq \left(1 - \rho\right) |A| ^{2} - C \left(1 + |A|\right), \\
& a^{ij} \rho_{i} \rho_{j} \leq C \left(1 + |A| ^{2}\right), \\
& \left| a^{ij} d_{i} \rho_{j} \right| \leq C \left(1 + |A|\right).
\end{aligned}
\end{equation}

At the maximum point, the first-order condition is

\begin{equation}\label{eq:3.7}
\frac{w_{i}}{w} = - K u_{i} - N d_{i} - \frac{\rho_{i}}{\rho}.
\end{equation}
This relation will be used for the mixed terms below.

By $a^{ij}u_{i} = u_{j} / w^{2}$ and $u_{j}\nu_{j}^{k} = a^{k\ell}w_{\ell}$, we obtain

\[
\begin{aligned}
& a^{ij} u_{i} \rho_{j} = - \frac{u_{j} \left(\phi d_{k}\right)_{j} \nu^{k}}{w^{2}} - \frac{\phi d_{k} a^{k \ell} w_{\ell}}{w^{2}} \\
& = - \frac{u_{j} \left(\phi d_{k}\right)_{j} \nu^{k}}{w^{2}} + \frac{\phi d_{k} a^{k \ell}}{w} \left(K u_{\ell} + N d_{\ell} + \frac{\rho_{\ell}}{\rho}\right).
\end{aligned}
\]

Note that the term with $K$ satisfies

\[
\left| \frac{K \phi d_{k} a^{k \ell} u_{\ell}}{w} \right| = \left| \frac{K \phi d_{k} u_{k}}{w^{3}} \right| \leq \frac{CK}{w^{2}}.
\]

We use \eqref{eq:3.5} and $\rho\geq 1-\phi_{0}$ to control other terms. Then

\begin{equation}\label{eq:3.8}
\left| a^{ij} u_{i} \rho_{j} \right| \leq \frac{C}{w} + \frac{CK}{w^{2}} + \frac{C |A|}{w}.
\end{equation}
The factor $w^{-1}$ will be used below to absorb the remaining terms.

By \eqref{eq:3.5} and \eqref{eq:3.7}, at the maximum point we have

\[
\begin{aligned}
& 0 \geq L \Psi = K L u + N L d + \frac{L \rho}{\rho} + |A| ^{2} - \nu^{k} f_{k} \\
& + a^{ij} \left(K u_{i} + N d_{i}\right) \left(K u_{j} + N d_{j}\right) + \frac{2}{\rho} a^{ij} \left(K u_{i} + N d_{i}\right) \rho_{j}.
\end{aligned}
\]
For the last step we have used
\[\begin{aligned}
&\frac{a^{ij}w_iw_j}{w^2}
-\frac{a^{ij}\rho_i\rho_j}{\rho^2}\\
&\qquad =a^{ij}(Ku_i+Nd_i)(Ku_j+Nd_j)
+\frac{2a^{ij}(Ku_i+Nd_i)\rho_j}{\rho}.
\end{aligned}
\]

Since

\[
a^{ij} u_{i} u_{j} = 1 - \frac{1}{w^{2}}, \quad | a^{ij} u_{i} d_{j} | = \frac{| D u \cdot D d |}{w^{2}} \leq \frac{1}{w},
\]

Applying \eqref{eq:3.6}, \eqref{eq:3.8}, and dropping the non-negative term $N^{2} a^{ij} d_{i} d_{j}$ we obtain

\[
\begin{aligned}
& L \Psi \geq - \frac{Kf}{w} + \frac{|A| ^{2}}{\rho} + K^{2} \left(1 - \frac{1}{w^{2}}\right) \\
& - C \left(1 + \frac{K^{2}}{w^{2}} + |A| + \frac{K |A|}{w}\right).
\end{aligned}
\]
or
\[
\begin{aligned}
& L \Psi \geq \frac{|A| ^{2}}{\rho} + K^{2} \left(1 - \frac{1}{w^{2}}\right) \\
& - C \left(1 + \frac{K}{w} + \frac{K^{2}}{w^{2}} + |A| + \frac{K |A|}{w}\right).
\end{aligned}
\]

Since $\rho\leq 1+\phi_{0}$, Young's inequality gives

\[
C |A| + \frac{C K |A|}{w} \leq \frac{|A| ^{2}}{2 \left(1 + \phi_{0}\right)} + C \left(1 + \frac{K^{2}}{w^{2}}\right).
\]

At an interior maximum point we have $L\Psi\leq0$. Hence, for some fixed $C\geq 1$, we have
\[
0\geq L \Psi \geq \frac{\left| A \right| ^{2}}{2 \left(1 + \phi_{0}\right)} + K^{2} \left(1 - \frac{C}{w^{2}}\right) - C.
\]
We now choose $K \geq 1$ sufficiently large that $K^{2} / 2 > C(K + 1)$. Since $K\geq1$, the preceding inequality implies
\begin{equation}\label{eq:3.9}
0 \geq L \Psi \geq \frac{\left| A \right| ^{2}}{2 \left(1 + \phi_{0}\right)} + K^{2} \left(1 - \frac{C}{w^{2}}\right) - C (K + 1).
\end{equation}
If $w^{2} \geq 2C$, then the right-hand side of \eqref{eq:3.9} is strictly positive, a contradiction. Hence $w^{2} < 2C$.

We now derive the uniform bound from the above maximum point estimate. If $t_0 = 0$, we have $w(x_0,t_0)\leq \sqrt{1 + \|Du_0\|_{L^\infty(\Omega)}^2}$. Combining this with the preceding two estimates, for the fixed choices of $N$ and $K$ we always have $w(x_0,t_0)\leq C$, where $C$ is the constant above. Then, for any $(x,t)\in \overline{\Omega}\times [0,T]$, the maximum property gives

\[\begin{aligned}
w(x,t)&\leq w(x_0,t_0)\,
\frac{\rho(x_0,t_0)}{\rho(x,t)}\\
&\quad\times
\exp\Bigl(K[u(x_0,t_0)-u(x,t)]
+N[d(x_0)-d(x)]\Bigr).
\end{aligned}
\]

Applying $1 - \phi_0 \leq \rho \leq 1 + \phi_0$ and $0 \leq d \leq \| d\|_{L^{\infty}}$ and absorbing the fixed terms into the constant $C$, we obtain \eqref{eq:3.3}.

\end{proof}

\begin{remark}\label{rem:shifted}
The same argument applies, up to minor changes, to solutions of the shifted equation
\begin{equation}\label{eq:shifted-intro}
v_t=a^{ij}(Dv)D_{ij}v+f(x)w_v-\mu,
\qquad
D_\gamma v=\phi w_v,
\end{equation}
where $\mu\in\mathbb{R}$ is a fixed constant. Indeed, the linearized operator $L$ is unchanged, while
\[
Lv=\mu-\frac{f(x)}{w_v}
\]
instead of $Lv=-f/w_v$. The additional term $K\mu$ in $KLv$ is absorbed into $C(K+1)$ with a constant depending on $\mu$, so the same bound \eqref{eq:3.3}, with $w$ replaced by $w_v$, holds for $v$.
\end{remark}

\medskip

We briefly summarize the mechanism of the gradient estimate. On the boundary, take $e_n=\gamma$ inward and write $p_n=\phi\sqrt{1+|p|^2}$. Then
\[
\frac{\partial}{\partial p_n}\left(\sqrt{1+|p|^2}-\phi p_n\right)
=\frac{p_n}{\sqrt{1+|p|^2}}-\phi=0.
\]
Thus the normal derivative of $w-\phi D_\gamma u$ does not contain the problematic term $u_{\gamma\gamma}$. Adding $Nd$ with $d\ge0$ and $Dd=\gamma$ gives the boundary normal derivative the required sign, while the positive term $K^2(1-w^{-2})$ in the interior produces the exponential bound \eqref{eq:3.3}.

\subsection{Comparison principles}

We first prove the comparison principle for two classical solutions. This special case will be used in particular to establish uniqueness, and it also shows that a larger forcing produces a larger solution whenever the initial data are ordered in the same way.

\begin{proposition}[Comparison of classical solutions]\label{comp1}
Let $T>0$, let $f_1,f_2\in C^1(\overline{\Omega})$ satisfy $f_1\geq f_2$ on $\overline{\Omega}$, and let $u_1,u_2$ be smooth solutions of \eqref{1_1}--\eqref{1_2} with forcings $f_1,f_2$ respectively and the same boundary datum $\phi$. If
\[
u_1(x,0)\geq u_2(x,0)\qquad\text{on }\overline{\Omega},
\]
then
\[
u_1(x,t)\geq u_2(x,t)\qquad\text{on }\overline{\Omega}\times[0,T].
\]
\end{proposition}

\begin{proof}
Write $w_i=\sqrt{1+|Du_i|^2}$ and $v=u_1-u_2$. Using the divergence form \eqref{1_1div}, we have
\begin{equation}\label{eq:diff-comp}
\frac{v_t}{w_1}
=D_i\bigl(A^{ij}D_jv\bigr)+b^iD_iv+(f_1-f_2),
\end{equation}
where
\[
A^{ij}(x,t)=\int_0^1\frac{1}{w(p_2+\sigma(p_1-p_2))}
a^{ij}(p_2+\sigma(p_1-p_2))\,d\sigma
\]
is uniformly positive definite on $\Omega\times[0,T]$, and $b^i$ is bounded. Here $p_i=Du_i$.

Assume for contradiction that $v$ attains a negative minimum at $(x_0,t_0)\in\overline{\Omega}\times(0,T]$. Since $v(\cdot,0)\geq0$, we have $t_0>0$. At an interior minimum $x_0\in\Omega$, we have $Dv=0$ and $D^2v\geq0$, while $v_t\leq0$. Since $f_1-f_2\geq0$, equation \eqref{eq:diff-comp} is compatible only with equality in all terms; the strong parabolic minimum principle then forces $v$ to be constant on $\Omega\times[0,t_0]$, contradicting $v(\cdot,0)\geq0$ and $v(x_0,t_0)<0$.

Hence $x_0\in\partial\Omega$. At a boundary minimum we have $D_\tau v=0$ for all tangential directions $\tau$. Since both $u_1$ and $u_2$ satisfy the same boundary condition, the difference of the boundary identities can be written as
\[
\beta^iD_iv=0\qquad\text{on }\partial\Omega,
\qquad
\beta\cdot\gamma\geq c_0>0.
\]
Indeed, $\beta$ is the integral of the gradient of $p\mapsto p\cdot\gamma/\sqrt{1+|p|^2}$ along the segment from $Du_2$ to $Du_1$, and
\[
\beta\cdot\gamma\geq \int_0^1\frac{1-|\phi|}{w(p_\sigma)}\,d\sigma
\geq \frac{1-\phi_0}{\sqrt{1+C^2}}>0
\]
on a bounded solution. Since $D_\tau v=0$ at $x_0$, we have $\beta\cdot Dv=(\beta\cdot\gamma)D_\gamma v$. The boundary point lemma for a negative boundary minimum gives $D_\gamma v>0$, a contradiction. Therefore $v\geq0$ on $\overline{\Omega}\times[0,T]$.
\end{proof}

The preceding proposition compares two exact solutions. For later applications we need a more general version, in which the functions compared with a solution satisfy the equation only in the sense of inequalities. This leads to the following notion of barriers.

Fix $T>0$ and let $f_-,f_+\in C^1(\overline{\Omega})$. We say that a smooth function $\underline u$ on $\overline{\Omega}\times[0,T]$ is a \emph{subsolution relative to $f_-$} for \eqref{1_1}--\eqref{1_2} if, with $w_{\underline u}=\sqrt{1+|D\underline u|^2}$,
\begin{align*}
&\partial_t\underline u-a^{ij}(D\underline u)D_{ij}\underline u
\leq f_-(x)w_{\underline u}
\quad\text{in }\Omega\times(0,T],\\
&D_\gamma\underline u\geq\phi\,w_{\underline u}
\quad\text{on }\partial\Omega\times[0,T],
\qquad
\underline u(\cdot,0)\leq u_0.
\end{align*}
Similarly, a smooth function $\overline u$ on $\overline{\Omega}\times[0,T]$ is a \emph{supersolution relative to $f_+$} if, with $w_{\overline u}=\sqrt{1+|D\overline u|^2}$,
\begin{align*}
&\partial_t\overline u-a^{ij}(D\overline u)D_{ij}\overline u
\geq f_+(x)w_{\overline u}
\quad\text{in }\Omega\times(0,T],\\
&D_\gamma\overline u\leq\phi\,w_{\overline u}
\quad\text{on }\partial\Omega\times[0,T],
\qquad
\overline u(\cdot,0)\geq u_0.
\end{align*}
These boundary inequalities are equivalent to $\nu(\underline u)\cdot\gamma\geq\phi$ and $\nu(\overline u)\cdot\gamma\leq\phi$, respectively. With the inward normal convention, these are the orientations relevant for a lower and an upper barrier, as the proof below shows.

The following theorem generalizes Proposition \ref{comp1} from the comparison of two exact solutions to the comparison of a solution with sub- and supersolutions. Its proof follows the same maximum-principle strategy, but the inequalities require a careful treatment of the lower-order terms.

\begin{theorem}[Comparison with barriers]\label{comp2}
Let $T>0$ and let $f,f_-,f_+\in C^1(\overline{\Omega})$ satisfy
\[
f_-(x)\leq f(x)\leq f_+(x)\qquad\text{on }\overline{\Omega}.
\]
Assume that $\underline u$ is a subsolution relative to $f_-$ and $\overline u$ is a supersolution relative to $f_+$ on $\Omega\times[0,T]$, with
\[
\underline u(\cdot,0)\leq u_0\leq\overline u(\cdot,0).
\]
Let $u$ be the solution of \eqref{1_1}--\eqref{1_2} with forcing $f$. Then
\[
\underline u(x,t)\leq u(x,t)\leq\overline u(x,t)
\qquad\text{on }\overline{\Omega}\times[0,T].
\]
\end{theorem}

\begin{proof}
We first prove the lower bound. Set $z=\underline u-u$, $p=Du$, and $\underline p=D\underline u$. From the equation for $u$ and the subsolution inequality for $\underline u$,
\[
z_t\leq a^{ij}(\underline p)D_{ij}\underline u-a^{ij}(p)D_{ij}u
+f_-(x)w_{\underline u}-f(x)w_u.
\]
Writing $\underline u=u+z$, we have
\[
a^{ij}(\underline p)D_{ij}\underline u-a^{ij}(p)D_{ij}u
=a^{ij}(\underline p)D_{ij}z+\bigl(a^{ij}(\underline p)-a^{ij}(p)\bigr)D_{ij}u.
\]
Since $a^{ij}$ is smooth on bounded sets of gradients, the matrix-valued difference $a(\underline p)-a(p)$ is Lipschitz in $\underline p-p=Dz$. Its contraction with $D_{ij}u$ therefore produces a first-order term $b_1^iD_iz$ with $b_1^i$ bounded. Likewise,
\[
f_-(x)w_{\underline u}-f(x)w_u
=f_-(x)\bigl(w_{\underline u}-w_u\bigr)+(f_--f)w_u.
\]
The function $w(p)=\sqrt{1+|p|^2}$ is smooth with bounded gradient on bounded sets of $p$, so $w(\underline p)-w(p)$ is also Lipschitz in $\underline p-p=Dz$. Absorbing this term into a bounded coefficient $b_2^i$, we obtain
\begin{equation}\label{eq:sub-diff}
z_t\leq a^{ij}(\underline p)D_{ij}z+b^iD_iz
\end{equation}
in $\Omega\times(0,T]$, where $b^i=b_1^i+b_2^i$ is bounded and the forcing residual $(f_--f)w_u$ is non-positive and has been dropped.

On $\partial\Omega\times(0,T]$ the subsolution and solution identities give
\[
D_\gamma z=D_\gamma\underline u-D_\gamma u
\geq\phi\bigl(w_{\underline u}-w_u\bigr)=\phi q^iD_iz,
\qquad
q^i=\int_0^1\frac{p_\sigma^i}{w(p_\sigma)}\,d\sigma,
\]
where $p_\sigma=(1-\sigma)p+\sigma\underline p$. Hence
\begin{equation}\label{eq:sub-oblique}
\beta^iD_iz\geq0\quad\text{on }\partial\Omega\times(0,T],
\qquad
\beta:=\gamma-\phi q.
\end{equation}
We have $|p_\sigma\cdot\gamma|<w(p_\sigma)$ for every $\sigma$, so $|q\cdot\gamma|<1$. It follows that
\[
\beta\cdot\gamma=1-\phi(q\cdot\gamma)\geq1-|\phi|\geq1-\phi_0>0.
\]
Thus \eqref{eq:sub-oblique} is a uniformly oblique boundary condition of the correct sign for comparison. The matrix $(a^{ij}(\underline p))$ is uniformly positive definite on $\overline{\Omega}\times[0,T]$ because $\underline u$ is smooth up to the boundary, and $z(\cdot,0)\leq0$.

Suppose now that $z$ attains a positive maximum at $(x_0,t_0)\in\overline{\Omega}\times[0,T]$. Since $z(\cdot,0)\leq0$, we must have $t_0>0$. If $x_0\in\Omega$, then $Dz=0$, $D^2z\leq0$, and $z_t\geq0$ at the maximum. As $(a^{ij}(\underline p))$ is positive definite, \eqref{eq:sub-diff} can only hold with equality in all terms. The strong parabolic maximum principle then forces $z$ to be constant on $\Omega\times[0,t_0]$, contradicting $z(\cdot,0)\leq0$ and $z(x_0,t_0)>0$.

If $x_0\in\partial\Omega$, then $D_\tau z=0$ in every tangential direction. Since $\beta\cdot\gamma>0$, the vector $\beta$ points strictly into $\Omega$. The boundary point lemma for a positive boundary maximum therefore gives $\beta\cdot Dz<0$. This contradicts \eqref{eq:sub-oblique}, which requires $\beta\cdot Dz\geq0$. Hence $z\leq0$ on $\overline{\Omega}\times[0,T]$, that is, $\underline u\leq u$.

For the upper bound, set $\widetilde z=u-\overline u$ and $\bar p=D\overline u$. Using the equation for $u$, the supersolution inequality for $\overline u$, and $f\leq f_+$, the same rearrangement gives
\[
\widetilde z_t\leq a^{ij}(p)D_{ij}\widetilde z+\widetilde b^iD_i\widetilde z
\quad\text{in }\Omega\times(0,T],
\]
where $\widetilde b^i$ is bounded. Indeed, the forcing residual now is $(f-f_+)w_{\overline u}\leq0$, while the differences of the coefficients and of $w$ are again linear in $D\widetilde z$. On $\partial\Omega\times(0,T]$ we have
\[
D_\gamma\widetilde z=D_\gamma u-D_\gamma\overline u
\geq\phi\bigl(w_u-w_{\overline u}\bigr)=\phi\tilde q^iD_i\widetilde z,
\]
where $\tilde q$ is the integral of $\nabla w$ along the segment joining $p$ and $\bar p$. Thus $\tilde\beta\cdot D\widetilde z\geq0$ with $\tilde\beta=\gamma-\phi\tilde q$ and $\tilde\beta\cdot\gamma\geq1-\phi_0>0$. Since $\widetilde z(\cdot,0)=u_0-\overline u(\cdot,0)\leq0$, the maximum-principle argument above applies and yields $\widetilde z\leq0$, that is, $u\leq\overline u$. This proves the theorem.
\end{proof}

\subsection{Global existence}

\begin{proof}[Proof of Theorem \ref{thm:global}]
Suppose that a smooth solution is defined on $\overline{\Omega}\times[0,T]$. By Lemma \ref{lem2_1},
\[
\|u_t\|_{L^\infty(Q_T)}\leq C_0:=\|u_t(\cdot,0)\|_{L^\infty(\Omega)}.
\]
Consequently,
\[
u(x,t)=u_0(x)+\int_0^t u_t(x,s)\,ds,\qquad
\osc_{Q_T}u\leq \osc_{\overline{\Omega}}u_0+2C_0T.
\]
Proposition \ref{pro:3.1} then gives a bound for $w=\sqrt{1+|Du|^2}$ on $Q_T$ depending only on the data and $T$, but not on the solution. Thus the coefficient matrix $(a^{ij}(Du))$ is uniformly elliptic on $Q_T$ and the boundary operator is uniformly oblique. Standard parabolic estimates and the continuation theorem for quasilinear uniformly parabolic equations with oblique boundary conditions (see \cite{LSU,lieb}) show that the solution can be extended to every finite time interval. Hence it exists globally.

Uniqueness follows from the comparison principle in Proposition \ref{comp1} above: applying it to any two classical solutions with the same initial and boundary data, in both orders, yields equality. The asserted regularity follows from standard parabolic boundary estimates and the assumed compatibility conditions. This proves Theorem \ref{thm:global}.
\end{proof}

\section{Translating solitons: uniqueness and asymptotics}\label{sect4}

\subsection{Uniqueness of translating solitons}

The following uniqueness argument is adapted from the proof of Theorem~2.6 of Altschuler and Wu \cite{AW}.
\begin{proposition}\label{prop:unique}
Suppose that $(v_i,\lambda_i)$, $i=1,2$, are two classical solutions of \eqref{eq:bvp} in $C^2(\overline{\Omega})\cap C^3(\Omega)$ with the same $f$ and $\phi$. Then $\lambda_1=\lambda_2$, and $v_1-v_2$ is a constant.
\end{proposition}

\begin{proof}
By adding a constant to $v_1$ we may assume that $z:=v_1-v_2\geq0$ on $\overline{\Omega}$. Both $v_1$ and $v_2$ solve the same nonlinear equation with right-hand sides $\lambda_1,\lambda_2$. Linearizing the difference gives
\begin{equation}\label{eq:unique-lin}
\mathcal L z:=\bar a^{ij}D_{ij}z+\bar b^iD_iz=\lambda_1-\lambda_2,
\end{equation}
where $(\bar a^{ij})$ is uniformly elliptic on $\overline{\Omega}$ and $\bar b^i$ is bounded.

First suppose that $\lambda_1<\lambda_2$, so that the right-hand side of \eqref{eq:unique-lin} is strictly negative. The minimum of $z$ cannot be attained in the interior, because at an interior minimum $Dz=0$ and $D^2z\geq0$, which would make $\mathcal L z\geq0$. Subtracting the minimum of $z$ if necessary, we may assume that $z$ attains the value $0$ at some boundary point $\xi\in\partial\Omega$. Since $z$ is not constant, the boundary point lemma gives a strict sign for the inward normal derivative: $D_\gamma z(\xi)\neq0$ (in fact $D_\gamma z(\xi)>0$).

On the other hand, at the boundary minimum $\xi$ we have $D_\tau z(\xi)=0$ for every tangential direction $\tau$, so
\[
D_\tau v_1(\xi)=D_\tau v_2(\xi)=:p_\tau.
\]
The boundary conditions give, for $i=1,2$,
\[
\frac{D_\gamma v_i(\xi)}
{\sqrt{1+|p_\tau|^2+(D_\gamma v_i(\xi))^2}}
=\phi(\xi).
\]
For fixed $p_\tau$ and $|\phi(\xi)|<1$, the function
\[
s\longmapsto \frac{s}{\sqrt{1+|p_\tau|^2+s^2}}
\]
is strictly increasing on $\mathbb{R}$ and maps $\mathbb{R}$ onto $(-1,1)$. Hence $D_\gamma v_1(\xi)=D_\gamma v_2(\xi)$, which gives $D_\gamma z(\xi)=0$, a contradiction. Thus $\lambda_1=\lambda_2$.

When $\lambda_1=\lambda_2$, the right-hand side of \eqref{eq:unique-lin} is zero. If $z$ were nonconstant, its minimum would again be attained on $\partial\Omega$, and the same boundary argument would give $D_\gamma z=0$ at a boundary minimum, contradicting the Hopf boundary point lemma. Therefore $z$ is constant. This proves uniqueness of $\lambda$ and uniqueness of $v$ up to an additive constant.
\end{proof}

\subsection{From uniform-in-time gradient bounds to translating solitons}

The following proposition is the key bridge between parabolic estimates and the elliptic problem \eqref{eq:bvp}. It shows that a uniform-in-time gradient bound alone already implies existence and uniqueness of a translating soliton and convergence of the flow, with no a priori assumption on solvability of \eqref{eq:bvp}.

\begin{proposition}\label{prop:uniform-gradient}
Let $\mu\in\mathbb{R}$ be fixed, and suppose that $u$ is a global smooth solution of
\begin{equation}\label{eq:shifted}
\left\{
\begin{aligned}
&u_t=a^{ij}(Du)D_{ij}u+f(x)w-\mu
&&\text{in }\Omega\times[0,\infty),\\
&D_\gamma u=\phi w
&&\text{on }\partial\Omega\times[0,\infty).
\end{aligned}
\right.
\end{equation}
with
\[
\sup_{t\geq0}\|Du(\cdot,t)\|_{L^\infty(\Omega)}\leq C_g<\infty.
\]
Then there exist unique constants $c,c_\infty\in\mathbb{R}$ and a function $V\in C^{2,\alpha}(\overline{\Omega})$, unique up to an additive constant, such that $(V,c+\mu)$ solves \eqref{eq:bvp} and
\[
u(\cdot,t)-ct\longrightarrow V+c_\infty
\quad\text{in }C^{2,\alpha}(\overline{\Omega})\quad(t\to\infty)
\]
for every $0<\alpha<1$. If $\mu=0$, then $c$ is the unique translating speed.
\end{proposition}

\begin{proof}
The gradient bound makes the matrix $(a^{ij}(Du))$ uniformly elliptic. Set $q=u_t$. Differentiating \eqref{eq:shifted} and its boundary condition in time gives
\[
q_t=a^{ij}(Du)q_{ij}+\left(f\nu^i-\frac{2}{w}a^{ij}w_j\right)q_i,
\qquad
\beta^i q_i=0\quad\text{on }\partial\Omega,
\]
where $\beta=\gamma-\phi\nu$ and $\beta\cdot\gamma=1-\phi^2\geq1-\phi_0^2>0$. By Lemma \ref{lem2_1}, $|q|\leq M_0:=\|q(\cdot,0)\|_\infty$. Let
\[
M(t)=\max_{\overline{\Omega}}q(\cdot,t),
\qquad
m(t)=\min_{\overline{\Omega}}q(\cdot,t).
\]
The parabolic maximum principle and the boundary point lemma imply that $M(t)$ is nonincreasing and $m(t)$ is nondecreasing. Since both are bounded, the limits
\[
M_\infty=\lim_{t\to\infty}M(t),
\qquad
m_\infty=\lim_{t\to\infty}m(t)
\]
exist and $m_\infty\leq M_\infty$.

Fix $x_*\in\Omega$ and a sequence $t_k\to\infty$. For $R>0$ and $k$ large enough, define
\[
u_k(x,s)=u(x,t_k+s)-u(x_*,t_k),
\qquad (x,s)\in\overline{\Omega}\times[-R,R].
\]
The gradient bound gives a uniform bound for the spatial oscillation of $u$ on each time slice, while $|u_t|\leq M_0$ controls the time variation. Hence $u_k$ is uniformly bounded on every fixed set $\overline{\Omega}\times[-R,R]$. Since the equation is uniformly parabolic with smooth coefficients and uniformly oblique boundary condition, standard parabolic Schauder estimates give uniform $C^{2+\alpha,1+\alpha/2}$ bounds on compact subsets of $(-R,R)\times\overline{\Omega}$. After extracting a diagonal subsequence, we obtain a global-in-time limit
\[
u_k\longrightarrow U
\quad\text{in }C^{2+\alpha,1+\alpha/2}_{\mathrm{loc}}(\mathbb{R}\times\overline{\Omega}).
\]
The function $U$ solves \eqref{eq:shifted} and satisfies the same boundary condition. Set $Q=U_s$. Then $Q$ solves the linearized equation and the homogeneous oblique boundary condition. For each fixed $s\in\mathbb{R}$, passing to the limit in the definition of $u_k$ gives
\[
\max_{\overline{\Omega}}Q(\cdot,s)=M_\infty,
\qquad
\min_{\overline{\Omega}}Q(\cdot,s)=m_\infty.
\]
If $Q$ were not constant, then $M_\infty>m_\infty$, and the strong parabolic maximum principle together with the boundary point lemma would force $Q$ to be constant, a contradiction. Hence $Q\equiv c$ for some constant $c$. Writing $V(x)=U(x,s)-cs$, which is independent of $s$, we obtain $U(x,s)=V(x)+cs$. Substituting into \eqref{eq:shifted} shows that
\[
c=a^{ij}(DV)D_{ij}V+f(x)w_V-\mu,
\qquad
D_\gamma V=\phi w_V,
\]
so $(V,c+\mu)$ solves \eqref{eq:bvp}. Moreover $V(x_*)=U(x_*,0)=0$.

By Proposition \ref{prop:unique}, the translating speed $c+\mu$ and the normalized profile $V$ are uniquely determined. Therefore the whole normalized family converges:
\[
u(x,t)-u(x_*,t)\longrightarrow V(x)
\quad\text{as }t\to\infty
\]
uniformly on $\overline{\Omega}$. Now set
\[
h(x,t)=u(x,t)-ct-V(x).
\]
Since both $u$ and $V+ct$ solve \eqref{eq:shifted} and satisfy the same boundary condition, $h$ solves a linear uniformly parabolic equation with homogeneous oblique boundary condition. Thus
\[
\max_{\overline{\Omega}}h(\cdot,t)\ \text{is nonincreasing},\qquad
\min_{\overline{\Omega}}h(\cdot,t)\ \text{is nondecreasing}.
\]
The normalized convergence above implies $\osc_{\overline{\Omega}}h(\cdot,t)\to0$. The oscillation is nonincreasing and nonnegative, so it tends to zero along the whole time line. Hence both the maximum and minimum converge to a common constant $c_\infty$, and $h(\cdot,t)\to c_\infty$ uniformly. Standard parabolic estimates upgrade the convergence to $C^{2,\alpha}$.
\end{proof}

\begin{proof}[Proof of Theorem \ref{thm:conditional}]
Let $(v,\lambda)$ solve \eqref{eq:bvp}. Since $v+\lambda t$ also solves \eqref{1_1} with the same boundary condition and $u_0-v$ is bounded on $\overline{\Omega}$, comparison (Proposition \ref{comp1}, after adding a sufficiently large constant to $v$) gives a constant $C>0$ such that
\[
|u(x,t)-\lambda t-v(x)|\leq C
\qquad\text{on }\Omega\times[0,\infty).
\]
Set $\widetilde u=u-\lambda t$. Then $\widetilde u$ solves \eqref{eq:shifted} with $\mu=\lambda$. As noted in Remark \ref{rem:shifted}, the gradient estimate applies to this shifted equation with constants depending only on the data and on $\lambda$, and in particular uniformly in $t$: the only change is that $L\widetilde u=\lambda-f/w$, and the extra term $K\lambda$ is absorbed into $C(K+1)$. Since $\widetilde u-v$ is bounded, its oscillation is uniformly bounded, and therefore
\[
\sup_{t\geq0}\|D\widetilde u(\cdot,t)\|_{L^\infty(\Omega)}
=\sup_{t\geq0}\|Du(\cdot,t)\|_{L^\infty(\Omega)}<\infty.
\]
Applying Proposition \ref{prop:uniform-gradient} to $\widetilde u$ with $\mu=\lambda$, we find that $\widetilde u$ converges to $V+c_\infty$ along a speed $c$, where $(V,\lambda+c)$ solves \eqref{eq:bvp}. Proposition \ref{prop:unique} and the fact that $(v,\lambda)$ itself solves \eqref{eq:bvp} imply $\lambda+c=\lambda$, hence $c=0$, and $V=v+\text{const}$. Absorbing this constant into $c_\infty$ gives
\[
u(\cdot,t)-\lambda t\longrightarrow v+c_\infty
\quad\text{in }C^{2,\alpha}(\overline{\Omega}).
\]
Uniqueness of $\lambda$ and of $v$ up to constants is Proposition \ref{prop:unique}.
\end{proof}

\section{Large forcing: a uniform-in-time gradient estimate}\label{sect5}

\subsection{The uniform estimate}

In this section we remove the $Ku$ term from the auxiliary function and show that a sufficiently large forcing itself yields a uniform-in-time gradient bound. Without this term, the interior maximum estimate no longer controls the oscillation of $u$; instead, the large forcing bounds the mean curvature at an interior maximum directly and hence controls the gradient there. Let $u$ be a smooth solution on $Q_T=\overline{\Omega}\times[0,T]$, and let $d,\phi,\rho$ be as in Section \ref{sect3}. Thus
\[
w=\sqrt{1+|Du|^2},\quad
\nu^k=\frac{u_k}{w},\quad
\rho=1-\phi d_k\nu^k,\quad
1-\phi_0\leq\rho\leq1+\phi_0.
\]
Set
\begin{equation}\label{eq:G}
G=Nd+\log(w\rho),
\end{equation}
where $N>0$ will be chosen below. We first record the boundary estimate for $G$ as a lemma.

\begin{lemma}[Boundary estimate for $G$]\label{lem:G-boundary}
There exists a constant $C_b>0$, depending only on $\Omega$ and on the $C^2$ norm of $\phi$, such that for every $N\geq C_b+1$, the function $G$ defined in \eqref{eq:G} has no maximum point $(x_0,t_0)$ with $t_0>0$ and $x_0\in\partial\Omega$.
\end{lemma}

\begin{proof}
Suppose that $G$ attains a maximum at $(x_0,t_0)$ with $t_0>0$ and $x_0\in\partial\Omega$. Choose normal coordinates at $x_0$ with $e_n=\gamma$ inward. Then $d_\alpha=0$, $d_n=1$, $d_{\alpha n}=0$, and $\phi_n=0$ on the boundary. The calculation in Case one of the proof of Proposition \ref{pro:3.1}, with $K=0$, gives
\[
G_n=N-\frac{d_{\alpha\beta}u_\alpha u_\beta}{w^2(1-\phi^2)}
+\frac{(1+\phi^2)u_\alpha\phi_\alpha}{w(1-\phi^2)^2}.
\]
Using $|u_\alpha|/w\leq1$ and the bounds on $d,\phi$, we obtain
\[
G_n\geq N-C_b,
\]
where $C_b$ depends only on $\Omega$ and on the $C^2$ norm of $\phi$ (and not on $f,T,u$). If $N\geq C_b+1$, then $G_n>0$ at a boundary maximum with $t_0>0$, contradicting the fact that $G_n\leq0$ at such a maximum (since $e_n$ is inward). This proves the lemma.
\end{proof}

We fix once and for all
\begin{equation}\label{eq:N-choice}
N\geq C_b+1.
\end{equation}

Now suppose that $(x_0,t_0)$ is an interior maximum of $G$ over $Q_T$ with $t_0>0$. At this point the first-order condition is
\begin{equation}\label{eq:G-first}
\frac{w_i}{w}=-Nd_i-\frac{\rho_i}{\rho}.
\end{equation}
Let $L$ be the operator from Section \ref{sect2}. We have, as in \eqref{eq:3.5},
\[
L\rho=(1-\rho)|A|^2+\phi d_k a^{k\ell}f_\ell
-a^{ij}(\phi d_k)_{ij}\nu^k
-2a^{ij}(\phi d_k)_i\nu_j^k
-f\nu^j(\phi d_k)_j\nu^k.
\]
Consequently,
\begin{equation}\label{eq:Lh-general}
L\rho\geq(1-\rho)|A|^2-C\bigl(1+|A|+|f|+|Df|\bigr),
\end{equation}
where $C$ depends on geometry and on $\|\phi\|_{C^2}$ but not on $N,f,T,u$. We also record
\[
Ld=a^{ij}d_{ij}+f\nu^j d_j\geq -C(1+|f|),
\qquad
|a^{ij}d_i \rho_j|\leq C(1+|A|),
\]
and $\rho\geq1-\phi_0>0$.

Using \eqref{eq:G-first}, the maximum condition $LG\leq0$, and the same expansion as in Section \ref{sect3}, we obtain
\begin{align*}
LG&=NLd+\frac{L\rho}{\rho}+|A|^2-\nu^kf_k
+N^2a^{ij}d_id_j+\frac{2N}{\rho}a^{ij}d_i \rho_j\\
&\geq \frac{|A|^2}{\rho}-C_N\bigl(1+|A|+|f|+|Df|\bigr).
\end{align*}
Here we dropped $N^2a^{ij}d_id_j\geq0$ and absorbed the lower-order terms using \eqref{eq:Lh-general}. Since $\rho\leq1+\phi_0$, Young's inequality gives, for a constant $c_0=c_0(\phi_0)>0$ and a large constant $C_N$ depending only on $N$ and the fixed data,
\begin{equation}\label{eq:LG-curv}
LG\geq c_0|A|^2-C_N\bigl(1+|f|+|Df|\bigr).
\end{equation}
All dependence on $f$ has been kept explicitly; $c_0$ and $C_N$ do not depend on $f$, $T$, or the solution $u$.

Let
\[
H:=\frac{1}{w}a^{ij}(Du)D_{ij}u
\]
be the mean curvature of the graph. Since $u$ solves \eqref{1_1},
\[
H=\operatorname{div}\left(\frac{Du}{w}\right)=\frac{u_t}{w}-f(x).
\]
At each point the shape operator has $H$ as its trace, so the Cauchy--Schwarz inequality gives
\begin{equation}\label{eq:H-A}
|A|^2\geq\frac{H^2}{n}.
\end{equation}
At an interior maximum with $t_0>0$ we have $LG\leq0$. Combining this with \eqref{eq:LG-curv} and \eqref{eq:H-A} yields
\[
\left|\frac{u_t}{w}-f\right|^2
\leq C_1^2\bigl(1+|f|+|Df|\bigr)
\]
for a constant $C_1>0$ depending only on $n,\Omega,\phi_0,\|\phi\|_{C^2},\|d\|_{C^3}$ (through $N$). Thus
\begin{equation}\label{eq:f-large-key}
\left|f-\frac{u_t}{w}\right|
\leq C_1\sqrt{1+|f|+|Df|}
\qquad\text{at }(x_0,t_0).
\end{equation}

\begin{theorem}[Uniform-in-time gradient estimate for large forcing]\label{thm:large}
Let $\Omega\subset\mathbb{R}^n$ be a bounded smooth domain, $f\in C^\infty(\overline{\Omega})$, and $\phi\in C^\infty(\partial\Omega)$ with $|\phi|\leq\phi_0<1$. Let $C_1$ be the constant in \eqref{eq:f-large-key}. Suppose that there exists $\delta>0$ such that
\begin{equation}\label{eq:growth}
|f(x)|-C_1\sqrt{1+|f(x)|+|Df(x)|}\geq\delta
\qquad\text{for all }x\in\overline{\Omega}.
\end{equation}
Then for every smooth initial datum $u_0$ satisfying $D_\gamma u_0=\phi\sqrt{1+|Du_0|^2}$ on $\partial\Omega$, the global solution of Theorem \ref{thm:global} satisfies
\begin{equation}\label{eq:uniform-grad}
\sup_{t\geq0}\|Du(\cdot,t)\|_{L^\infty(\Omega)}
\leq C,
\end{equation}
where $C$ depends only on $n,\Omega,\phi_0,\|\phi\|_{C^2},\|d\|_{C^3},f,u_0$ and $\delta$, but not on $t$. Consequently $(f,\phi)$ is admissible, there exist a unique translating speed $c$ and a unique (modulo constants) translating soliton $(v,c)$ solving \eqref{eq:bvp}, and
\[
u(\cdot,t)-ct\longrightarrow v+c_\infty
\quad\text{in }C^{2,\alpha}(\overline{\Omega})
\]
for some constant $c_\infty$.
\end{theorem}

\begin{proof}
Fix $T>0$ and let $u$ solve \eqref{1_1}--\eqref{1_2} on $Q_T$. By Lemma \ref{lem2_1},
\[
|u_t|\leq M:=\|u_t(\cdot,0)\|_{L^\infty(\Omega)}.
\]
Let $G$ be as in \eqref{eq:G} with $N$ chosen in \eqref{eq:N-choice}, and take a maximum point $(x_0,t_0)\in Q_T$ of $G$. If $t_0=0$, then
\[
\begin{aligned}
G(x_0,0)&=Nd(x_0)+\log\bigl(w(x_0,0)\rho(x_0,0)\bigr)\\
&\leq N\|d\|_\infty+\log\Bigl(\|w(\cdot,0)\|_{L^\infty(\Omega)}\|\rho(\cdot,0)\|_{L^\infty(\Omega)}\Bigr)\\
&\leq C_{\mathrm{in}},
\end{aligned}
\]
where $C_{\mathrm{in}}$ depends only on the initial data and geometry. If $t_0>0$ and $x_0\in\partial\Omega$, this is impossible by the boundary estimate above. If $t_0>0$ and $x_0\in\Omega$, then \eqref{eq:f-large-key} and the growth condition \eqref{eq:growth} give
\[
\left|f(x_0)-\frac{u_t(x_0,t_0)}{w(x_0,t_0)}\right|
\leq |f(x_0)|-\delta.
\]
Hence
\[
\frac{|u_t(x_0,t_0)|}{w(x_0,t_0)}
\geq |f(x_0)|-\left|f(x_0)-\frac{u_t(x_0,t_0)}{w(x_0,t_0)}\right|
\geq\delta,
\]
so
\[
w(x_0,t_0)\leq\frac{M}{\delta}\leq\frac{M+1}{\delta}.
\]
Therefore, in all cases,
\[
G(x_0,t_0)\leq \max\left\{C_{\mathrm{in}},
N\|d\|_\infty+\log\left(\frac{M+1}{\delta}(1+\phi_0)\right)\right\}
=:C_G,
\]
where $C_G$ is independent of $T$. Since $G(x,t)\leq G(x_0,t_0)\leq C_G$ and $Nd\geq0$, we have
\[
\log(w\rho)\leq C_G,
\]
hence
\[
w(x,t)\leq\frac{e^{C_G}}{\rho(x,t)}
\leq\frac{e^{C_G}}{1-\phi_0}
\qquad\text{for all }(x,t)\in Q_T.
\]
The right-hand side is independent of $T$ and $t$. Letting $T\to\infty$ proves \eqref{eq:uniform-grad}.

Applying Proposition \ref{prop:uniform-gradient} with $\mu=0$ now yields existence of a translating soliton $(v,c)$, uniqueness of $(v,c)$ modulo constants by Proposition \ref{prop:unique}, and convergence of the flow. This also proves that $(f,\phi)$ is admissible. The proof is complete.
\end{proof}

\begin{corollary}\label{cor:large-parameter}
Let $\Lambda\in\mathbb{R}$ be a parameter, and let $a,b\in C^\infty(\overline{\Omega})$ satisfy
\[
b_0:=\inf_{\overline{\Omega}}|b|>0,
\qquad
f_\Lambda(x)=\Lambda\,b(x)+a(x).
\]
For each fixed compatible smooth initial datum $u_0$, there exist constants $\Lambda_0=\Lambda_0(u_0)>0$ and $C=C(u_0)>0$ such that for every $|\Lambda|\geq \Lambda_0$, the global solution with initial datum $u_0$ satisfies
\[
\sup_{t\geq0}\|Du(\cdot,t)\|_{L^\infty(\Omega)}\leq C.
\]
In particular, for all sufficiently large $|\Lambda|$ the pair $(f_\Lambda,\phi)$ is admissible and the flow converges to a translating soliton with speed $c_\Lambda$. The constants $\Lambda_0$ and $C$ may depend on $u_0$, but not on $\Lambda$. More precisely, writing $M_\Lambda=\|u_t(\cdot,0)\|_{L^\infty(\Omega)}$, they may be chosen to depend only on $\sup_{|\Lambda|\geq \Lambda_0}M_\Lambda/|\Lambda|$ and on the fixed data $a,b,\Omega,\phi$. If $b\equiv1$ and $a\equiv0$, so that $f_\Lambda\equiv \Lambda$, then for all sufficiently large $|\Lambda|$ the corresponding limiting speed is nonzero and has the same sign as $\Lambda$.
\end{corollary}

\begin{proof}
For $|\Lambda|\geq1$,
\[
|f_\Lambda|\geq |\Lambda|b_0-\|a\|_\infty,
\]
and
\[
1+|f_\Lambda|+|Df_\Lambda|
\leq 1+\|a\|_\infty+\|Da\|_\infty
+|\Lambda|\bigl(\|b\|_\infty+\|Db\|_\infty\bigr).
\]
Hence the square-root term in \eqref{eq:growth} is bounded by $C_{a,b}\sqrt{|\Lambda|}$. Therefore
\[
|f_\Lambda|-C_1\sqrt{1+|f_\Lambda|+|Df_\Lambda|}
\geq b_0|\Lambda|-\|a\|_\infty-C_1C_{a,b}\sqrt{|\Lambda|},
\]
which is at least $b_0|\Lambda|/2$ for $|\Lambda|$ sufficiently large. Applying Theorem \ref{thm:large} gives the result. The formula for the speed is
\[
c_\Lambda=\frac{\int_\Omega f_\Lambda\,dx-\int_{\partial\Omega}\phi\,d\sigma}
{\int_\Omega(1+|Dv_\Lambda|^2)^{-1/2}\,dx},
\]
whose numerator equals $\Lambda\int_\Omega b\,dx+\int_\Omega a\,dx-\int_{\partial\Omega}\phi\,d\sigma$. Since $b$ is continuous and nowhere zero on the connected domain $\Omega$, the integral $\int_\Omega b\,dx$ is nonzero. Hence the numerator, and therefore $c_\Lambda$, has the sign of $\Lambda\int_\Omega b\,dx$ for all sufficiently large $|\Lambda|$.
\end{proof}

Theorem \ref{thm:large} and Corollary \ref{cor:large-parameter} prove Theorem \ref{thm:large-intro}. In particular, the large forcing problem is solvable in every dimension and on every smooth bounded domain under the sole bound $|\phi|\leq\phi_0<1$, with no convexity assumption.

\subsection{Sharpness: failure of uniform gradient bounds for general forcing}

The following counterexample shows that the growth condition in Theorem \ref{thm:large} cannot be removed.

\begin{proposition}\label{prop:counterexample}
Let $\Omega=B_1(0)\subset\mathbb{R}^n$ be the unit ball, let $\phi=0$ on $\partial\Omega$, and let
\[
f(x)=\Lambda\left(\frac{n}{n+2}-|x|^2\right),
\]
where
\[
\Lambda\geq \frac{3\sqrt3}{2}(n+2).
\]
Then the translating soliton problem \eqref{eq:bvp} has no classical solution. Consequently $(f,0)$ is not admissible. Nevertheless, with $u_0=0$, the global smooth solution exists for all time, and it must satisfy
\[
\sup_{t\geq0}\|Du(\cdot,t)\|_{L^\infty(B_1)}=\infty.
\]
\end{proposition}

\begin{proof}
Let $\omega_n=|B_1|$. A direct calculation gives
\[
\int_{B_1}|x|^2\,dx=\frac{n}{n+2}\omega_n,
\]
so $\int_{B_1}f(x)\,dx=0$. Since $\phi=0$, any solution $(v,\lambda)$ of \eqref{eq:bvp} must satisfy
\[
\lambda\int_{B_1}\frac{1}{w_v}\,dx
=\int_{B_1}f(x)\,dx-\int_{\partial B_1}\phi\,d\sigma=0,
\]
hence $\lambda=0$. Thus $v$ would be a stationary solution satisfying
\[
\operatorname{div}\left(\frac{Dv}{\sqrt{1+|Dv|^2}}\right)=-f(x).
\]
For any $0<r<1$, integrating this equation over $B_r$ yields
\[
\left|\int_{B_r}f(x)\,dx\right|
=\left|\int_{\partial B_r}\frac{Dv}{\sqrt{1+|Dv|^2}}\cdot\eta\,d\sigma\right|
<|\partial B_r|,
\]
where $\eta$ is the outward unit normal of $\partial B_r$. Indeed, $\left|Dv/\sqrt{1+|Dv|^2}\right|<1$ pointwise and $v$ is smooth, so the inequality is strict. On the other hand,
\[
\int_{B_r}f(x)\,dx
=\Lambda\frac{n\omega_n}{n+2}r^n(1-r^2),
\qquad
|\partial B_r|=n\omega_n r^{n-1},
\]
and therefore the necessary condition becomes
\[
\frac{\Lambda}{n+2}r(1-r^2)<1
\qquad\text{for every }0<r<1.
\]
The function $r\mapsto r(1-r^2)$ attains its maximum at $r=1/\sqrt3$, where its value is $2/(3\sqrt3)$. Consequently one must have
\[
\Lambda<\frac{3\sqrt3}{2}(n+2),
\]
contradicting the choice of $\Lambda$. Hence \eqref{eq:bvp} has no classical solution.

The initial datum $u_0=0$ satisfies $D_\gamma u_0=0=\phi\sqrt{1+|Du_0|^2}$ on $\partial B_1$, so Theorem \ref{thm:global} produces a global smooth solution. If in addition its gradient were bounded uniformly in time, Proposition \ref{prop:uniform-gradient} (with $\mu=0$) would produce a translating soliton, contradicting the first part of the proof. Thus the gradient necessarily blows up in sup-norm as $t\to\infty$.
\end{proof}

\begin{remark}\label{rem:arbitrary-forcing}
The proposition shows that for some smooth forcing the flow may be global without possessing a translating soliton, and the gradient norm must be unbounded in time. Therefore a uniform-in-time gradient estimate cannot be expected without additional structure on $f$, such as the large-forcing condition in Theorem \ref{thm:large}. This explains why the admissibility assumption in Theorem \ref{thm:conditional} is essential for general $f$.
\end{remark}

\section{Energy identity and the stationary case}\label{sect6}

We now derive the energy identity under the inward normal convention.

\begin{proposition}\label{prop:energy}
Let $u$ be a smooth solution of \eqref{1_1}--\eqref{1_2} on $\Omega\times[0,T]$, and define
\begin{equation}\label{eq:energy}
\begin{aligned}
\mathcal E(u(t))
={}&\int_\Omega w(x,t)\,dx-\int_\Omega f(x)u(x,t)\,dx\\
&+\int_{\partial\Omega}\phi(\sigma)u(\sigma,t)\,d\sigma.
\end{aligned}
\end{equation}
Then
\begin{equation}\label{eq:energy-dissipation}
\frac{d}{dt}\mathcal E(u(t))
=-\int_\Omega\frac{u_t^2}{w}\,dx\leq0.
\end{equation}
\end{proposition}

\begin{proof}
Using \eqref{1_1div} and $\operatorname{div}(Du/w)=u_t/w-f$, we compute
\begin{align*}
\frac{d}{dt}\int_\Omega w\,dx
&=\int_\Omega\frac{Du}{w}\cdot D u_t\,dx\\
&=-\int_\Omega\operatorname{div}\left(\frac{Du}{w}\right)u_t\,dx
-\int_{\partial\Omega}\frac{Du}{w}\cdot\gamma\,u_t\,d\sigma\\
&=-\int_\Omega\left(\frac{u_t}{w}-f\right)u_t\,dx
-\int_{\partial\Omega}\phi\,u_t\,d\sigma\\
&=-\int_\Omega\frac{u_t^2}{w}\,dx+\int_\Omega f u_t\,dx
-\int_{\partial\Omega}\phi\,u_t\,d\sigma.
\end{align*}
Here the boundary term in the integration by parts has a minus sign because $\gamma$ is the inward normal. Differentiating the other two terms in \eqref{eq:energy} and adding to the above identity gives \eqref{eq:energy-dissipation}.
\end{proof}

\begin{remark}
Without the boundary term $+\int_{\partial\Omega}\phi u\,d\sigma$ in \eqref{eq:energy}, the derivative would contain the additional term $-\int_{\partial\Omega}\phi u_t\,d\sigma$. The boundary term is therefore necessary for the monotone energy identity.
\end{remark}

Combining the comparison principle with the energy identity, we now describe the long-time behavior of solutions bounded between time-independent barriers.

\begin{corollary}\label{cor:bounded}
Under the assumptions of Theorem \ref{comp2}, suppose that the barriers $\underline u$ and $\overline u$ are defined for all $t\geq0$ and satisfy
\[
\sup_{t\geq0}\|\underline u(\cdot,t)\|_{L^\infty(\Omega)},\qquad
\sup_{t\geq0}\|\overline u(\cdot,t)\|_{L^\infty(\Omega)}<\infty.
\]
Then the solution $u$ is uniformly bounded in time, satisfies a uniform-in-time gradient bound, and converges as $t\to\infty$ to a stationary solution of \eqref{eq:bvp} with $\lambda=0$.
\end{corollary}

\begin{proof}
The sandwich estimate gives uniform boundedness of $u$. Proposition \ref{pro:3.1} then gives a uniform bound for $|Du|$, hence for $|u_t|$. The energy identity in Proposition \ref{prop:energy} above shows that
\[
\int_0^\infty\int_\Omega\frac{u_t^2}{w}\,dx\,dt<\infty.
\]
Uniform parabolic estimates give equicontinuity of $u_t$, so $u_t\to0$ uniformly as $t\to\infty$. Passing to a subsequence $t_j\to\infty$, we obtain a limit $v$ satisfying the stationary elliptic equation with prescribed contact angle, i.e. $(v,0)$ solves \eqref{eq:bvp}. Thus $(f,\phi)$ is admissible, and Theorem \ref{thm:conditional} yields convergence of the whole flow to a stationary solution.
\end{proof}

\end{document}